\documentclass[11pt,a4paper]{article}

\usepackage[utf8]{inputenc}
\usepackage[T1]{fontenc}
\usepackage{amsmath, amssymb, amsthm, amsfonts}
\usepackage{geometry}
\usepackage{hyperref}
\usepackage{enumerate}
\usepackage{authblk}

\newtheorem{theorem}{Theorem}[section]
\newtheorem{lemma}[theorem]{Lemma}
\newtheorem{corollary}[theorem]{Corollary}

\theoremstyle{definition}

\numberwithin{equation}{section}

\title{\textbf{On the Hineva-type Ricci inequalities for the submanifolds embedded in a Locally conformal K\"{a}hler Space Forms}}

\author[1,*]{Lokenath Ganguly(corresponding author)}
\author[2]{Mehraj Ahmed Lone}
\author[3]{Arindam Bhattacharyya}

\affil[1,*]{Department of Mathematics, Jadavpur University, Kolkata-700032, West Bengal, India \& Department of Mathematics, Bethune College, Kolkata-700006, West Bengal, India}
\affil[2]{Department of Mathematics, NIT Srinagar, Jammu and Kashmir-190006, India}
\affil[3]{Department of Mathematics, Jadavpur University, Kolkata-700032, West Bengal, India}

\date{ }

\begin{document}
	
	\maketitle
	
	\begin{abstract}
		This paper mainly deals with  several investigations related to the extrinsic and intrinsic geometric properties of submanifolds  of Locally Conformally K\"{a}hler spaceforms, in short, \textbf{\textit{l.c.k.}} spaceforms. We denote this \textbf{\textit{l.c.k.}} spaceform by $\tilde{M}(c)$. Here we derive the sharp inequalities for the Ricci curvature related to submanifolds of  $\tilde{M}(c)$. The principle idea of this paper is to conflate the ideas of Ricci intrinsic curvature and normed square value of the second fundamental form of the submanifold also with the squared mean curvature of the concerned one. The key idea of this content is to using Hineva inequality and derive it's accurate version in the given expanse. Also we determine the explicit bounds with it's special submanifold structures like Vaishman subanifolds, CR submanifolds, bi-slant submanifolds.
	\end{abstract}
	
	
	\section{Introduction}
    $\mathfrak{} $
	A notable work by Chen\cite{Chen1} determined the interplay between scalar curvature, Ricci curvature, and the squared normed of second fundamental form of the submanifold of the concerned spaceform with Chen's $\delta$-invariant  transformations.Later, extensions have been made to the geometric setup to incorporate intrinsic metrics such as the Casorati curvature and the squared norm of the second fundamental form. The total bound conditions from both sides, that is, an upper bound and a lower bound for the sectional curvature of a submanifold embedded in a concerned bigger Riemannian manifold, were developed by Hineva in the year 1984 by virtue of $||\mathfrak{h}|^2$ and $||\mathcal{H}||^2$ (see \cite{hineva1985submanifolds}, \cite{hineva1994note}), where $\mathfrak{h}$ means second fundamental form of the submanifold and $\mathcal{H}$ means mean curvature of the submanifold.In 1990, Prof.  Hineva refined the study of this field by stating unproven bounds on the Ricci curvature on both sides(\cite{hineva1990inequalities}).
	\begin{theorem}[A] \label{thm:A} \cite{hineva1990inequalities}
		Let $(M^n,g)$ be an $n$-dimensional submanifold of a Riemannian manifold $(\tilde{M}^{2m},\tilde{g})$. Then
		\begin{align}
			K(\Pi_p^2) &\geq \tilde{K}(\Pi_p^2) + \frac{n^2||\mathcal{H}||^2}{2(n-1)} - \frac{1}{2} \|\mathfrak{h}\|^2, \\
			K(\Pi_p^2) &\leq \tilde{K}(\Pi_p^2) + \frac{4-n}{2} \|\mathcal{H}\|^2 + \frac{n-2}{2n} \|\mathfrak{h}\|^2 + \sqrt{\frac{2(n-2)}{n}} \|\mathcal{H}\|^2 (\|\mathfrak{h}\|^2 - n\|\mathcal{H}\|^2), \\
			\mathrm{Ric}(X) &\leq \tilde{\operatorname{Ric}}_{T_p M}(X) + \frac{n^2||\mathcal{H}||^2}{4}, \\
			\mathrm{Ric}(X) &\geq \tilde{\mathrm{Ric}}_{T_p M}(X) + 2(n-1) \|\mathcal{H}\|^2 - \frac{n-1}{n} \|\mathfrak{h}\|^2 -\frac{n(n-2)}{n-1} \sqrt{\frac{(n-1)}{n}} \|\mathcal{H}\|^2 (\|\mathfrak{h}\|^2 - n\|\mathcal{H}\|^2)&.
		\end{align}
	\end{theorem}
	In the year 2008, she came up with a proof of the $3$rd  and $4$th  curvature bounds and discussed the equality conditions\cite{hineva2008submanifolds}. \par
	In the work \cite{1}, by Chen obtained a condition which is necessary for the existence of a minimal isometric immersions of a Riemannian manifold $M$. Also, the same note describes a sharp inequality featuring invariants like sectional and scalar curvatures and  $||\mathcal{H}||^2$. Later on, in the note \cite{4}, sharper inequalities are attained in the k-Ricci curvature and the operator for submanifolds of real spaceforms of an unrestricted codimension, along with equality cases.
	\begin{theorem}[B] \cite{4}
		Consider $M^n$ to be an $n$-dimensional submanifold of a real space form $\tilde{M}^{2m}(c)$. Then the following statements are true.
	\end{theorem}
	\noindent \textbf{(a)} For \( U \in T_{\mathfrak{p}}^1 M := \{ V \in T_{\mathfrak{p}} M| \ \ g(V, V)= 1\} \), we have
	\[
	\mathrm{Ric}(U) \leq (n-1)c + \frac{n^2}{4} \|\mathcal{H}\|^2.
	\]
	\textbf{(b)}The second inequality in (\ref{thm:A}) turns out to be an equality if the conditions are posed in the following manner: if \( \mathcal{H}({\mathfrak{p}}) = 0 \) and \( U \in T_{\mathfrak{p}}^1 M \) if and only if \( U \in \mathcal{N}({\mathfrak{p}}):=\{Z\in T_{\mathfrak{p}}M |\  g(Z, Y)= 0\ \  \forall \  Y \in T_{\mathfrak{p}}M \} \).
	
	\textbf{(c)} Also, the equality case in the second inequality of (\ref{thm:A}) is valid for every \( U \in T_{\mathfrak{p}}^1 M \) if and only if \( \mathfrak{p} \) is a geodesic point, or the point \( \mathfrak{p} \) is an umbilical point  \ and \( n = 2 \).\\
 These inequalities are distinctive and optimal, as several classes of manifolds discussed in Tripathi’s work \cite{Tripathi2025} attain them.  \\
	Following Hineva's contributions, we noted the following result.
	\begin{theorem}\cite{hineva2008submanifolds}
		Consider \((M^n,g)\) to be an \(n\)-dimensional submanifold of an \(m\)-dimensional Riemannian manifold \((\tilde{M}^m,\tilde{g})\). Then the following statements are true.
		
		\begin{enumerate}
			\item[(a)] For \(X \in T_{\mathfrak{p}}^1 M\), we have
			\begin{eqnarray}\label{HINEVAINE}
				\mathrm{Ric}(U) &\geq& \widetilde{{\mathrm{Ric}}_{T_{\mathfrak{p}} M}}(U)\nonumber\\& &+ \frac{n-1}{n} \left( 2n \|\mathcal{H}\|^2 - (n-2) \sqrt{\frac{n \|\mathcal{H}\|^2 (\|\mathfrak{h}\|^2 - n \|\mathcal{H}\|^2)}{n-1}} \right).
			\end{eqnarray}
			
			\item[(b)] The case of equality for the expression \eqref{HINEVAINE} holds for \(U \in T_{\mathfrak{p}}^1 M\) when      \(\mathfrak{p}\) is a quasi-umbilical point and vice versa,  that is, the matrices \((\mathfrak{h}_1^0)\) take the following form:
			\begin{eqnarray}\label{HINEVAMAT}
				\begin{pmatrix}
					\eta_n & 0 & \cdots & 0 \\
					0 & \nu_n & \cdots & 0 \\
					\vdots & \vdots & \ddots & \vdots \\
					0 & 0 & \cdots & \nu_n \\
					0 & 0 & \cdots & 0
				\end{pmatrix},
			\end{eqnarray}
			and the following quantity remains invariant for every $\tau $ takes its values from  $\{n+1,\ldots,m\}$
			\begin{eqnarray}\label{HINEVAMAT1}
				\frac{\eta_{\sigma} - \nu_{\sigma}}{\eta_{\sigma} + (n-1)\nu_{\sigma}}
			\end{eqnarray}
			   where \(\eta_n\) and \(\nu_n\) are two distinct eigenvalues for the matrices \((\mathfrak{h}_1^0)\) of the second fundamental form and
			\begin{eqnarray}\label{HINEVAMAT2}
				\eta_n = \frac{1}{n} \left( \text{trace}(\mathfrak{h}^n) \pm (n-1) \sqrt{\frac{n \text{trace}(\mathfrak{h}^n)^2 - (\text{trace}(\mathfrak{h}^n))^2}{n-1}} \right),
			\end{eqnarray}
			\begin{eqnarray}\label{HINEVAMAT3}
				\nu_n = \frac{1}{n} \left( \text{trace}(\mathfrak{h}^n) \pm \sqrt{\frac{n \text{trace}(\mathfrak{h} ^n)^2 - (\text{trace} \mathfrak{h}^n)^2}{n-1}} \right).
			\end{eqnarray}
			
			\item[(c)] The case of equality in \eqref{HINEVAINE} is valid for every \(U \in T_{\mathfrak{p}}^1 M\) if and only if \(\mathfrak{p}\) is an umbilical point.
		\end{enumerate}
		
	\end{theorem}
	
	Locally conformally K\"{a}hler manifolds are nothing but an almost Hermitian space  $( \tilde{M}, J, g )$ with the special property that the metric $g$ is locally conformal to a K\"{a}hler metric. Global geometry of a Locally Conformally K\"{a}hler manifold governed by a  $1$-form $\omega$, with the condition $d\omega= 0$,  known as the Lee form. If this Lee form vanishes then that Locally Conformally K\"{a}hler manifold is called a Vaishman manifold. Now our interest lies in the spaceform version of the Locally Conformally K\"{a}hler manifolds that is \textbf{\textit{l.c.k.}} of sectional curvature of $c$, which is determined by the action of the squared normed version of the Lee form noted in  \cite{Dragomir}.\par
	Hong, Matsumoto, and Tripathi \cite{Hong2005} made a constitutive contribution to the geometric study of these spaces. Their idea of work is simple but at the same time crucial, as it is to determine the basic inequalities regarding classical Chen invariants, initially optimized in several spaceforms like K\"{a}hler or real ones under the effect of $\omega$. These studies revolve around the norm of the Lee vector field $\bar{P}$ and its trace, alongside the interaction of ambient curvature. They further extend their investigations in the direction of finding the precise bounds on  $\theta$- slant, bi-slant submanifold version of the concerned spaceforms. \par
	Our study in this current exploration of Hineva-type inequalities depends on the refinement term(see, \ref{refinementterm}). The introduction of the refinement term is one of the applications of the systematic nourishment of the curvature decomposition of $R- \tilde{R}$ into symmetric $(0, 2)$-tensors by Tripathi and et al. \cite{Tripathi2025}. Based on the optimization techniques by Prof. S. Hineva \cite{Hineva1}, and remarkable work on the Locally Conformally K\"{a}hler manifold theory by  \cite{Lone1, Hong2005}, we present a sharp Hineva type inequality in this paper through the $\bar{P}$,  (\ref{refinementterm}) in the concerned setup.
	
	\section{Preliminaries}
	An almost Hermitian manifold $(\tilde{M}^{2m}, J, g)$ is termed to be a locally conformal K\"{a}hler manifold whenever every point of $\tilde{M}$ admits an open neighbourhood $W$ and a smooth map $\zeta: W \to \mathbb{R}$ such that the conformal deformation $g_0= e^{-\zeta}g|_W$ is a  K\"{a}hler metric. This special kind of manifold is more studied by L.Orena (see, \cite{Dragomir}), and an interesting factor about the existence of a closed $ 1$-form $ \omega$ is equivalent to the condition $d\Omega = \omega \wedge \Omega$, where $\Omega$ is the fundamental $2$-form is established by Vaisman (see, \cite{Vaisman}). \par
	Consider the Levi- Civita connection $\tilde{\nabla}$ on locally conformal K\"{a}hler manifold with the associated Lee form $\omega $  given the following equations obtained by L.Orena and Dragomir(\cite{Dragomir}); which is simply presented in \cite{Tripathi2005}.
	\begin{equation}
		(\tilde{\nabla}_ U J )V = \frac{1}{2} \{ \omega(JV)U - \omega(V)JU + g(U, V)B - \Omega(U, V)A \}
	\end{equation}
	where, $g(B,X)= \omega (X)$ for every vector field $X$ and $A = -JB$ its conjugate.\\
	Kashiwada’s formalism \cite{Kashiwada} defines the Lee tensor $\tilde{P}$ as a symmetric $(0, 2)$ tensor as follows, for any vector fields $U, V$ of $M$, 
	\begin{equation}
		\bar{P}(U, V) = -(\tilde{\nabla}_U \omega)V - \omega(U)\omega(V) + \frac{1}{2} \|\omega\|^2 g(U, V)
	\end{equation}
	Now in the spaceform setup of the locally conformally K\"{a}hler manifold $\tilde{M} (c)$ the Ricci curvature tensor $\tilde{R}$ takes a special form under the several influencing factors like the Lee form, Lee tensor and the fundamental tensor. The explicit form of $\tilde{R}$ determined by extensive work Kashiwada \cite{Kashiwada} and later on Hong et al. \cite{Hong2005}. The expression we obtain the references is,
	\begin{eqnarray}
		\begin{aligned}
			\tilde{R}(X, Y)Z &= \frac{c}{4} \{ g(Y, Z)X - g(X, Z)Y + \Omega(Y, Z)JX - \Omega(X, Z)JY + 2\Omega(X, Y)JZ \} \\
			&+ \frac{3}{4} \{ \bar{P}(Y, Z)X - \bar{P}(X, Z)Y + g(Y, Z)t X - g(X, Z)t Y \}  \\
			&- \frac{1}{4} \{ \bar{P}(JY, Z)JX - \bar{P}(JX, Z)JY + \Omega(Y, Z)tJX - \Omega(X, Z)tJY + 2\Omega(X, Y)tJZ \}.
		\end{aligned}
	\end{eqnarray}
Now we fix a notation as follows,
	\begin{equation}
		\text{For every tangent vector } U \ \text{of } M, JU= tU+ qU
	\end{equation}   
    	where $tU$ denotes the tangential component of $JU$ and $qU$ being the same but the normal counterpart. 
	Substantial development of this geometry under the constant holomorphic constant sectional curvature $c$ and non-vanishing Lee form by researchers like Mehraj and et al. and Tripathi (see \cite{Lone1, Tripathi2025}) significantly requires Ricci curvature limits. In other words, the geometric constraints like the Lee form and others naturally ask for the Hineva bounds in this special setup. \par
	Now, consider a submanifold $M^n$, of dimension $n$ inside a \textbf{\textit{l.c.k.}} $\tilde{M}(c)$. Then the Gauss formula is given by
	\begin{equation}
		\tilde{\nabla}_U V = \nabla_U V + \mathfrak{h}(U, V),\ \ \ \text{ for every vector fields } U, V   \text{ of } M
	\end{equation}
	where $h$ denotes the second fundamental form of the submanifold $M$ in $\tilde{M}$. By the virtue of the fact of $\mathfrak{h}$ is a $(1,1)$ tensor we can define the mean curvature
	\begin{equation}
		H = \frac{\text{trace}\  \mathfrak{h}}{n} 
        \end{equation}
	
Considering the Ricci curvature in the direction of the vector field $X$, which already has its lower bound as described in Hineva extrinsic refinement. Labeling that bound as  $\mathcal{E}(\mathcal{H}, \mathfrak{h})$ to simplify the computations. That is,
	\begin{equation}\label{refinementterm}
		\mathcal{E}(\mathcal{H}, \mathfrak{h}) = \frac{n-1}{n} \left[ 2n\|\mathcal{H}\|^2 - \|\mathfrak{h}\|^2 - (n-2)\sqrt{\frac{n\|\mathcal{H}\|^2 (\|\mathfrak{h}\|^2 - n\|\mathcal{H}\|^2)}{n-1}} \right]
	\end{equation}
	Significance of the term $\mathcal{E}(\mathcal{H}, \mathfrak{h})$ can be viewed to resolve the balance between the squared mean curvature($\|\mathcal{H}\|^2$) and total squared normed value of the second fundamental form($\|\mathfrak{h}\|^2$). This estemate is quite follows form the works of Hineva \cite{Hineva1, hineva1985submanifolds}, Decu et al. \cite{Decu}.
	Proceeding to compute the Hineva-type inequalities in \textbf{\textit{l.c.k.}} as demonstrated in the paper \cite{hineva2008submanifolds}, we allow ourselves to retain the scheme as in \cite{Tripathi2025}. In the paper \cite{Tripathi2025}, the authors beautifully explain the interplay between the Ricci curvature bounds with respect to the shape operator relative to the special framework they took, namely under the effect of the Kulkarni--Nomizu tensor.\\
	Under the locally conformally K\"{a}hler environment, we need to tune the strings of computations for the desired inequality, consider an orthonormal system of basis $\{e_{\alpha}\}_{\alpha= 1}^n$ for $T_{\mathfrak{p}}M$ with the constraint that $e_1= X$, along with this further assume that $\{\xi_{n+1}, \dots, \xi_{2m}\}$ be an orthonormal basis for  $T_{\mathfrak{p}}^\perp M$, where $\mathfrak{p} \in M$.
	Now, we take a linear map $A_r: T_{\mathfrak{p}}M \rightarrow T_{\mathfrak{p}}M$ for every $r$ takes values from the set  $\{ n+1, n+2, \cdots, 2m\}$ defined by,
	\begin{eqnarray}\label{ar}
		g( A_rX, Y)= g(\mathfrak{h}(X, Y), \xi _r)\ \ \text{for every } X, Y \in T_{\mathfrak{p}}M
	\end{eqnarray}
	Clearly for each $A_r$ defined as (\ref{ar}) can be written in the matrix notation as follows,
	$$(A_r)_{lm}= g(\mathfrak{h}(e_l, e_m), \xi _r)= \mathfrak{h}^r _{lm} \ \ \text{for every } l, m \in \{1,2, \cdots n\} \ \text{and } r\in \{ n+1, n+2, \cdots, 2m\}$$
	Since $A_r$ is a linear map, it is convenient to define the trace of $A_r$ as,
	\begin{equation}\label{Hr}
		\mathcal{H}^r= \frac{\text{trace} (A_r)}{n}, \ \ \text{for all } r\  \text{satisfying } n+1\leq r \leq 2m
	\end{equation}
	So, it immediately follows that,
	\begin{equation}\label{hr}
		\mathcal{H}^r= \sum_{\sigma=1}^n \mathfrak{h}^r _{\sigma \sigma} \ \ \text{for all } r\  \text{satisfying } n+1\leq r \leq 2m
	\end{equation}
	Now to consolidate the terms in the computation we define
	\begin{equation}\label{qr}
		Q_r = \mathfrak{h}_{11}^r (n\mathcal{H}^r - \mathfrak{h}_{11}^r) - \sum_{i=2}^n (\mathfrak{h}_{1i}^r)^2, \ \ \text{for all } r\in \{ n+1, n+2, \cdots, 2m\}
	\end{equation}
	Binding the expressions (\ref{ar}), (\ref{Hr}), (\ref{hr}) with the help of Cauchy-Schwarz inequality, we obtain
	\begin{equation}\label{qrinequality}
		Q_r \geq \frac{n}{2(n-1)}(\mathfrak{h}_{11}^r)^2 - \frac{n}{n-1}\mathcal{H}^r \mathfrak{h}_{11}^r + \frac{n^2(\mathcal{H}^r)^2}{2(n-1)} - \frac{1}{2}\|\mathfrak{h}^r\|^2.
	\end{equation}
	Through the work of Hineva over the years, a systematic algebraic approach reveals the relationship between the $\Vert{}\mathcal{H}\Vert{}^2$ and $\Vert{}\mathfrak{h}\Vert{}^2$ of the second fundamental form. Later on, following the algebraic formalism investigated by Tripathi \cite{Hong2005, Tripathi2025}, we utilize the following lemma to refine the extrinsic component of our main results.
	\begin{lemma}[Hineva \cite{hineva1985submanifolds}] \label{HinevaExact}
		Let $A = (a_{ij})$ be a symmetric matrix ($n \geq 2$). Let $a = \text{trace}(A)$ and $b = N(A) = \sum_{i,j=1}^n a_{ij}^2$ denote the trace and the square of the norm of $A$, respectively. Then, for any pair of distinct indices (typically associated with the plane spanned by $e_{n-1}$ and $e_n$), the following inequalities hold:
		\begin{enumerate}
			\item[\textbf{(i)}] The sharp upper bound is given by:
			\begin{equation}
				a_{n-1,n-1}a_{nn} - a_{n-1,n}^2 \leq \frac{1}{2n^2} \left[ (4-n)a^2 + n(n-2)b + 2|a|\sqrt{2(n-2)(bn - a^2)} \right].
			\end{equation}
			
			\item[\textbf{(ii)}] The sharp lower bound is given by:
			\begin{equation}
				a_{n-1,n-1}a_{nn} - a_{n-1,n}^2 \geq \begin{cases}
					\frac{a^2}{2(n-1)} - \frac{b}{2} & \text{for } \frac{a^2}{b} < n-1, \\
					0 & \text{for } n-1 \leq \frac{a^2}{b}.
				\end{cases}
			\end{equation}
		\end{enumerate}
		The equality in the upper bound holds if and only if the matrix $A$ is transformed into a specific diagonal form where the eigenvalues satisfy a quasi-umbilical distribution. In the geometric setting of submanifolds, where we identify $A$ with the shape operator $A_r$, these constraints imply $a = n\mathcal{H}^r$ and $b = \|\mathfrak{h} ^r\|^2$.
	\end{lemma}
	Lemma (\ref{HinevaExact}) actually conveys that in the locally conformally K\"{a}hler framework, we can determine when a submanifold is immersed inside the ambient manifold as an invariant under quasi-umbilical maps follows from each normal section $\xi_r$ we are endowed with a  Ricci inequality.
	\section{Main Result}
	\begin{theorem}
		Suppose that $M^n$ be  submanifold of a \textbf{\textit{l.c.k.}} $\tilde{M}^{2m}(c)$ with Lee form $\omega$.
		\begin{enumerate}
			\item For an arbitrary  unit tangent vector $X \in T_{\mathfrak{p}}M$, the Ricci curvature satisfies the following inequality:
			\begin{equation}\label{maintheorem1}
				\begin{aligned}
					\mathrm{Ric}((X) \geq & \frac{c}{4} \left[ (n-1) + 3\|tX\|^2 \right] \\
					& + \frac{3}{4} \left[ (n-2)\bar{P}(X, X) + \text{trace}(\bar{P}|_{TM}) + \Phi(\bar{P}, X) \right] \\
					& + \mathcal{E}(\mathcal{H}, \mathfrak{h})
				\end{aligned}
			\end{equation}
			where $\bar{P}$ is the Lee tensor of $\tilde{M}(c)$, $t$ is the tangential projection of the complex structure $J$, $\mathcal{H}$ is the mean curvature, and $\mathfrak{h}$ is the second fundamental form.
			\item The equality holds for a unit tangent vector $X \in T_{\mathfrak{p}}M$ if and only if, with respect to an orthonormal basis $\{e_1 = X, \dots, e_n\}$ of $T_{\mathfrak{p}}M$ and $\{\xi_{n+1}, \dots, \xi_{2m}\}$ of $T_{\mathfrak{p}}^\perp M$, the following conditions are satisfied:
			\begin{enumerate}[(i)]
				\item For each $r \in \{n+1, \dots, 2m\}$, the shape operator $A_r$ along the normal direction to the  vector $\xi_r$ takes the structure:
				\begin{equation} \label{matrix_form}
					A_r = \begin{pmatrix}
						\eta_r & 0 & \dots & 0 \\
						0 & \nu_r & \dots & 0 \\
						\vdots & \vdots & \ddots & \vdots \\
						0 & 0 & \dots & \nu_r
					\end{pmatrix}
				\end{equation}
				where $\eta_r$ and $\nu_r$ are the principal curvatures of $M^n$ at $\mathfrak{p}$.
				\item The submanifold $M^n$ is to be invariantly quasi-umbilical, with respect to $X$, such that for every normal direction where ${\mathcal{H}}^r \neq 0$, the ratio:
				\begin{equation} \label{ratio_const}
					\frac{|\eta_r - \nu_r|}{|\eta_r + (n-1)\nu_r|} = \text{constant}
				\end{equation}
				is invariant on the normal bundle.
			\end{enumerate}
		\end{enumerate}  
	\end{theorem}
	
	\begin{proof}
		Using the notations same as the equations (\ref{ar}), (\ref{Hr}), (\ref{hr}), (\ref{qr}) and (\ref{qrinequality}) we can be the Ricci curvature $\mathrm{Ric}(X)$ deduced from the Gauss equation as follows,
		\begin{equation}
			\mathrm{Ric}((X) = \sum_{i=2}^n \tilde{K}(e_i \wedge X) + \sum_{r=n+1}^{2m} \sum_{i=2}^n \left[ \mathfrak{h}_{11}^r \mathfrak{h}_{ii}^r - (\mathfrak{h}_{1i}^r)^2 \right],
		\end{equation}
		where $\tilde{K}(e_i \wedge X)$ represents the sectional curvature of the plane section spanned by $e_i$ and $X$ in the ambient \textbf{\textit{l.c.k.}} $\tilde{M}(c)$.\par
		On exploitation of the formula given by $\overline{\mathrm{Ric}(}(X) = \sum_{i=2}^n \tilde{K}(e_i \wedge X)$ useful to determine the Ricci curvature of $\tilde{M}(c)$.
		\begin{equation}
			\overline{\mathrm{Ric}(}(X) = \frac{c}{4} \left[ (n-1) + 3\|tX\|^2 \right] + \frac{3}{4} \left[ (n-2)\bar{P}(X, X) + \text{trace}(\bar{P}|_{TM}) + \Phi(\bar{P}, X) \right],
		\end{equation}
		where $\Phi(\bar{P}, X) = \sum_{i=1}^n g(JX, e_i) \bar{P}(Je_i, X) - \bar{P}(JX, JX)$.\par
		From the equation (\ref{qrinequality}) we can infer that this equation is nothing but a quadratic in  in $h_{11}^r$. Solving for the lower bound of this quadratic in terms of the discriminant and mean curvature invariants, we find:
		\begin{equation}\label{mainsum}
			Q_r \geq \frac{n-1}{n} \left[ 2n(\mathcal{H}^r)^2 - \|\mathfrak{h}^r\|^2 - (n-2)\sqrt{\frac{n(\mathcal{H}^r)^2 (\|\mathfrak{h}^r\|^2 - n(\mathcal{H}^r)^2)}{n-1}} \right].
		\end{equation}
		Summing (\ref{mainsum}) over $r = n+1, \dots, 2m$, we arrive at the desired inequality.\par
		For the case of equality, let us fix $X = e_1$. The Gauss equation concludes that the Ricci curvature is determined as $\mathrm{Ric}(X) = \mathrm{Ric}_{\tilde{M}}(X) + \sum_{r} Q_r$:
		\begin{equation}
			Q_r = \mathfrak{h}_{11}^r \sum_{i=2}^n \mathfrak{h}_{ii}^r - \sum_{i=2}^n (\mathfrak{h}_{1i}^r)^2
		\end{equation}
		From the Lemma (\ref{HinevaExact}), we exposed that the minimum of $Q_r$ is constrained by the condition $\sum_{i=1}^n \mathfrak{h}_{ii}^r = n\mathcal{H}^r$ and $\sum_{i,j=1}^n (\mathfrak{h}_{ij}^r)^2 = \|\mathfrak{h}^r\|^2$ is attained if and only if $\mathfrak{h}_{1j}^r = 0$ for $j > 1$ and $\mathfrak{h}_{22}^r = \mathfrak{h}_{33}^r = \dots = \mathfrak{h}_{nn}^r = \nu_r$. This directly implies the matrix form in \eqref{matrix_form}.\\
		To determine the equality condition of the expression in (\ref{qrinequality}) at some point $\mathfrak{p} \in M$,
		\begin{equation}
			Q_r = \frac{n-1}{n} \left[ (n\mathcal{H}^r)^2 - \|\mathfrak{h}^r\|^2 - (n-2) \sqrt{ \frac{n}{n-1} (\mathcal{H}^r)^2 (\|\mathfrak{h}^r\|^2 - n(\mathcal{H}^r)^2) } \right]
		\end{equation}
		Now, at this stage of exploration, we need a bit more of some algebraic properties of the map $A_r$ in the direction of $\xi _r$. The quasi-umbilical setup introduces the following structure as
		\begin{equation}
			A_r = \text{diag}(\eta_r, \nu_r, \dots, \nu_r)
		\end{equation}
		We must observe that, the Hineva bound explores that  $\|\mathcal{H}\|^2 = \sum_r (\mathcal{H}^r)^2$, $\|\mathfrak{h}\|^2 = \sum_r \|\mathfrak{h}^r\|^2$.
		From this observation and applying Cauchy-Schwarz inequality on  $(|\mathcal{H}^{n+1}|, \dots, |\mathcal{H}^{2m}|), \\
		\left(\sqrt{\|\mathfrak{h}^{n+1}\|^2 - n(\mathcal{H}^{n+1})^2}, \dots, \sqrt{\|\mathfrak{h}^{2m}\|^2 - n(\mathcal{H}^{2m})^2}\right)$, we obtain the following inequality:
		\begin{equation} \label{cauchy_sum}
			\sum_r \sqrt{(\mathcal{H}^r)^2 \left( \|\mathfrak{h}^r\|^2 - n(\mathcal{H}^r)^2 \right)} \leq \sqrt{ \left( \sum_r (\mathcal{H}^r)^2 \right) \left( \sum_r (\|\mathfrak{h}^r\|^2 - n(\mathcal{H}^r)^2) \right) }
		\end{equation}
		Through the equality condition of Cauchy- Schwarz inequality is that $(|\mathcal{H}^{n+1}|, \dots, |\mathcal{H}^{2m}|), \\
		\left(\sqrt{\|\mathfrak{h}^{n+1}\|^2 - n(\mathcal{H}^{n+1})^2}, \dots, \sqrt{\|\mathfrak{h}^{2m}\|^2 - n(\mathcal{H}^{2m})^2}\right)$ are proportional implies that
		\begin{equation} \label{prop_cond}
			\sqrt{\|\mathfrak{h}^r\|^2 - n(\mathcal{H}^r)^2} = k |\mathcal{H}^r|, \quad \text{for some constant } k \geq 0 , \text{for all }r \in\{ n+1, n+2,\cdots 2m\}
		\end{equation}
		Also the quasi-umbilical  indulgence that $\|\mathfrak{h}^r\|^2 = \eta_r^2 + (n-1)\nu_r^2$ and $n\mathcal{H}^r = \eta_r + (n-1)\nu_r$,
		\begin{equation}\label{qucondition}
			\|\mathfrak{h}^r\|^2 - n(\mathcal{H}^r)^2 = \frac{n-1}{n}(\eta_r - \nu_r)^2
		\end{equation}
		So the expressions (\ref{prop_cond}) and (\ref{qucondition}) we obtain that
		\begin{equation}
			\sqrt{\frac{n-1}{n}} |\eta_r - \nu_r| = k \frac{|\eta_r + (n-1)\nu_r|}{n}
		\end{equation}
		In other words,
		\begin{equation}
			\frac{|\eta_r - \nu_r|}{|\eta_r + (n-1)\nu_r|} = \text{constant}, \text{for all }r \in\{ n+1, n+2,\cdots 2m\}
		\end{equation}
	\end{proof}
	The foregoing theorem extrapolates further insights.

\begin{corollary}
Let $M^n$ be a CR-submanifold of a \textbf{\textit{l.c.k.}} $\widetilde{M}(c)$. For every unit vector $X$ in the distribution $\mathcal{D}$, 
\begin{align} 
\mathrm{Ric}((X) \geq {}& \frac{c}{4}(n+2) \nonumber\\
&+\frac{3}{4} \left\{ (n-2)\bar P(X,X) +\operatorname{trace}(\bar P|_{TM}) +\Phi(\bar P,X) \right\} +\mathcal{E}(\mathcal{H},\mathfrak{h}), 
\label{eq:CR-holomorphic} 
\end{align} 
where \[ \Phi(\bar P,X) = \sum_{i=1}^{n} g(JX,e_i)\bar P(Je_i,X) -\bar P(JX,JX). \]
For every unit vector $X$ in the normal distribution $\mathcal{D}^{\perp}$, 
\begin{align} 
\mathrm{Ric}((X) \geq {}& \frac{c}{4}(n-1) \nonumber\\ 
&+\frac{3}{4} \left\{ (n-2)\bar P(X,X) +\operatorname{trace}(\bar P|_{TM}) +\Phi(\bar P,X) \right\} +\mathcal{E}(\mathcal{H},\mathfrak{h}).
\label{eq:CR-totally-real} 
\end{align}
Here \[ \mathcal{E}(\mathcal{H},\mathfrak{h}) = \frac{n-1}{n} \left[ 2n\|\mathcal{H}\|^2-\|\mathfrak{h}\|^2 -\frac{n-2}{n-1} \|\mathcal{H}\| \sqrt{n\left(\|\mathfrak{h}\|^2-n\|\mathcal{H}\|^2\right)} \right]. \]
\end{corollary} 
\begin{corollary}
Let $M^n$ be a bi-slant submanifold of a \textbf{\textit{l.c.k.}} $\widetilde{M}(c)$ with orthogonal decomposition \[ TM=\mathcal{D}_1\oplus\mathcal{D}_2, \] where $\mathcal{D}_1$ and $\mathcal{D}_2$ have slant angles $\theta_1$ and $\theta_2$, respectively. Then, for every unit vector $X\in TM$

\begin{align}
\mathrm{Ric}(X) \geq {}& \frac{c}{4} \left[ n-1+ 3\left( \cos^2\theta_1\,\|X_1\|^2 + \cos^2\theta_2\,\|X_2\|^2 \right) \right] \nonumber\\ &+\frac{3}{4} \left\{ (n-2)\bar P(X,X) +\operatorname{trace}(\bar P|_{TM}) +\Phi(\bar P,X) \right\} +\mathcal{E}(\mathcal{H}, \mathfrak{h}). 
\label{eq:bi-slant-general} \end{align} 
Here \[ \Phi(\bar P,X) = \sum_{i=1}^{n} g(JX,e_i)\bar P(Je_i,X) -\bar P(JX,JX), \] and
\[ \mathcal{E}(\mathcal{H},\mathfrak{h}) = \frac{n-1}{n} \left[ 2n\|\mathcal{H}\|^2-\|\mathfrak{h}\|^2 -\frac{n-2}{n-1} \|\mathcal{H}\| \sqrt{n\left(\|\mathfrak{h}\|^2-n\|\mathcal{H}\|^2\right)} \right]. \]
\end{corollary}
\begin{corollary}
		Assume that $M$ is a submanifold of an \textbf{\textit{l.c.k.}} $\tilde{M}(c)$ and consider that the case of equality for the Hineva-type Ricci inequality is satisfied for every unit tangent vector $X \in T_{\mathfrak{p}}M$. Then, the normalized scalar curvature $\rho$ of $M$ is given by:
		\begin{equation}
			\rho = \frac{c+3\|\omega\|^2}{4} + \frac{3(c-\|\omega\|^2)}{2n(n-1)}\|t\|^2 + \frac{1}{n(n-1)} [ (n-2) \text{trace}(\bar{P}|_M) + \text{trace}(\bar{P}) ] + \mathcal{E}(\mathcal{H}, \mathfrak{h})
		\end{equation}
		where symbols carry usual meaning throughout the paper.
	\end{corollary}
	\begin{proof}
		This result can be obtained by using the equation (\ref{maintheorem1}) and the relation  $n(n-1)\rho = \sum_{\sigma=1}^n \mathrm{Ric}(e_{\sigma})$.
	\end{proof}
	\begin{corollary}
		Consider $M$ is a minimal submanifold of an \textbf{\textit{l.c.k.}} $\tilde{M}(c)$. Then the expression of the Hineva inequality is of the form,
		for any unit tangent vector $X \in T_{\mathfrak{p}}M$, the Ricci curvature satisfies the following inequality:
		\begin{equation}
			\begin{aligned}
				\mathrm{Ric}(X) \geq & \frac{c}{4} \left[ (n-1) + 3\|tX\|^2 \right] \\
				& + \frac{3}{4} \left[ (n-2)\bar{P}(X, X) + \text{trace}(\bar{P}|_{TM}) + \Phi(\bar{P}, X) \right] \\
				& - \frac{n-1}{n}\|\mathfrak{h}\|^2.
			\end{aligned}
		\end{equation}
	\end{corollary}
	\begin{proof}
		It follows from the definition of the minimal submanifold and equation (\ref{maintheorem1}).
	\end{proof}

	\begin{corollary}
		Consider $M$ to be a totally geodesic submanifold of an \textbf{\textit{l.c.k.}} $\tilde{M}(c)$. Then the expression of the Hineva inequality is of the form,
		for any unit tangent vector $X \in T_{\mathfrak{p}}M$, the Ricci curvature satisfies the following inequality:
		\begin{equation}
			\begin{aligned}
				\mathrm{Ric}(X) \geq & \frac{c}{4} \left[ (n-1) + 3\|tX\|^2 \right] \\
				& + \frac{3}{4} \left[ (n-2)\bar{P}(X, X) + \text{trace}(\bar{P}|_{TM}) + \Phi(\bar{P}, X) \right].
			\end{aligned}
		\end{equation}
	\end{corollary}
	\begin{proof}
		Immediately from the equation (\ref{maintheorem1}) and the conditions of totally geodesic submanifold.

	\end{proof}
	\section*{Conflict of interests}
	There are no conflicts of interest between authors.
    \section{Funding Declaration}
    The authors received no funding from any source.

	$^1, *$Department of Mathematics, \\
Bethune College\\
181. Bidhan Sarani\\
Kolkata-700006, INDIA\\
and\\
Department of Mathematics\\
188 Raja S. C. Mallick Road\\
Kolkata- 7000 32, INDIA\\
E-mail: lokenathganguly1@gmail.com\\

$^2$Department of Mathematics, \\
NIT Srinagar, Jammu and Kashmir-190006, India\\
E-mail: mehrajlone@nitsri.ac.in\\

$^3$Department of Mathematics\\
188 Raja S. C. Mallick Road\\
Kolkata- 7000 32, INDIA\\
E-mail: bhattachar1968@yahoo.co.in\\


\begin{thebibliography}{99}
		\bibitem{1}
		Chen B.Y.
		\newblock{\em Some pinching and classification theorems for minimal submanifolds.}
		\newblock Arch. Math. 60, 568-578 (1993)
		\bibitem{Chen1}
		B.-Y. Chen, \textit{Some $\delta$-invariants for submanifolds and their applications}, Mat. Contemp., \textbf{4} (1993), 27--40.
		\bibitem{4}
		Chen B.Y.
		\newblock{\em Relations between Ricci curvature and shape operator for submanifolds with arbitrary codimensions.}
		\newblock Glasg. Math. J. 41, 33-41 (1999)
		\bibitem{Lone1}
		M. A. Lone, \textit{A Lower Bound of Normalized Scalar Curvature for Submanifolds of LCK Space Form Using Casorati Curvatures}, Filomat, \textbf{31:15} (2017), 4925--4932.
		
		\bibitem{Lone2}
		M. A. Lone, M. A. Choudhary and T. Jalal, \textit{On nonexistence of warped product submanifolds of LCK manifolds}, Gulf J. Math., \textbf{6:2} (2018), 31--40.
		
		\bibitem{Bishop}
		R. L. Bishop and B. O'Neill, \textit{Manifolds of negative curvature}, Trans. Amer. Math. Soc., \textbf{145} (1969), 1--49.
		
		
		\bibitem{Tripathi2025}
		K. K. Verma, A. Mihai, I. Mihai, and M. M. Tripathi,
		\textit{Hineva inequality for Kulkarni-Nomizu tensor fields},
		Contemporary Mathematics, \textbf{811} (2025), 145--158.
		
		\bibitem{hineva1985submanifolds}
		S. Hineva
		\newblock{\em Submanifolds and the second fundamental tensor.}
		\newblock In: {\em Global differential geometry and global analysis 1984 (Berlin, 1984),} 194-203, Lecture Notes in Math., 1156, Springer, Berlin, 1985.
		\newblock MR0824067 (87k:53131)
		
		\bibitem{hineva1994note}
		S. Hineva and E. Beltchev,
		\newblock{\em A note on the submanifolds of a $\delta$-pinched manifold.}
		\newblock Annu. Univ. Sofia Fac. Math. Inform. 81 (1987), no. 1, 59-65 (1994).
		\newblock MR1291885 (96a:53046)
		
		\bibitem{hineva1990inequalities}
		S. Hineva
		\newblock{\em Inequalities for sectional curvature and the Ricci curvature of submanifolds.}
		\newblock In: {\em Mathematics and mathematical education (Slnchev Bryag, 1990),} 7-8, Publ. House Bulgar. Acad. Sci., Sofia, 1990.
		\newblock MR1110608
		\bibitem{hineva2008submanifolds}
		S. Hineva
		\newblock{\em Submanifolds for which a lower bound of the Ricci curvature is achieved.}
		\newblock J. Geom. 88 (2008), no. 1-2, 53-69.
		\newblock MR2398475 (2009c:53068)
		\bibitem{Hineva1}
		S. Hineva, \textit{Inequalities for the Ricci curvature of submanifolds}, Diff. Geom. and Appl. (1990), 252--257.
		
		\bibitem{Dragomir}
		S. Dragomir and L. Ornea, \textit{Locally Conformal Kaehler Geometry}, Progress in Math., vol. 155, Birkh\"{a}user, 1998.
		
		\bibitem{Decu}
		S. Decu, S. Haesen and L. Verstraelen, \textit{Optimal inequalities involving Casorati curvatures}, Bull. Transylv. Univ. Brasov, Ser B, \textbf{49} (2007), 85--93.
		
		\bibitem{Kashiwada}
		T. Kashiwada, \textit{Some properties of locally conformal K\"{a}hler manifolds}, Hokkaido Math. J., \textbf{11} (1982), 191--198.
		
		\bibitem{Verstraelen}
		L. Verstraelen, \textit{The geometry of eye and brain}, Soochow J. Math., \textbf{30} (2004), 367--376.
		\bibitem{Hong2005}
		S. Hong, K. Matsumoto, and M. M. Tripathi, \textit{Certain basic inequalities for submanifolds of locally conformal Kaehler space forms}, SUT J. Math., \textbf{41}(1) (2005), 75--94.
		\bibitem{Vaisman} I. Vaisman, \textit{On locally conformal almost K\"{a}hler manifolds}, Israel J. Math., \textbf{24} (1976), 338--351.
        \bibitem{Tripathi2005}
		S. Hong, K. Matsumoto, M. M. Tripathi, \textit{ Certain basic inequalities of  locally conformal Kaehler spaceforms}, SUT Journal of Mathematics, \textbf{Vol. 4} No. 1 (2005), 75--94.
	\end{thebibliography}
\end{document}